\documentclass[11pt,a4paper]{article}

\usepackage[margin=1in]{geometry}
\usepackage{amsmath,amssymb,amsthm,xcolor}
\usepackage[colorlinks=true,linkcolor=blue,citecolor=blue,urlcolor=blue]{hyperref}

\theoremstyle{plain}
\newtheorem{theorem}{Theorem}[section]
\newtheorem{proposition}[theorem]{Proposition}
\newtheorem{lemma}[theorem]{Lemma}

\theoremstyle{definition}
\newtheorem{definition}[theorem]{Definition}
\newtheorem{remark}[theorem]{Remark}

\numberwithin{equation}{section}

\newcommand{\C}{\mathbb{C}}
\newcommand{\R}{\mathbb{R}}
\newcommand{\Q}{\mathbb{Q}}
\newcommand{\Z}{\mathbb{Z}}
\newcommand{\F}{\mathbb{F}}
\DeclareMathOperator{\lcf}{lc}
\DeclareMathOperator{\charop}{char}
\newcommand{\lc}[1]{\lcf(#1)}
\newcommand{\E}{\mathcal{E}}
\definecolor{darkgreen}{rgb}{0.0, 0.5, 0.0}

\title{Seven squares from three polynomials}

\author{
Zrinka Franu\v{s}i\'c%
\thanks{
University of Zagreb Faculty of Science, Department of Mathematics, Croatia.
E-mail: \texttt{fran@math.hr}}
\and
Ana Jurasi\'c%
\thanks{
University of Rijeka Faculty of Mathematics, Croatia.
E-mail: \texttt{ajurasic@math.uniri.hr}}
}

\date{}

\begin{document}
\maketitle

\begin{abstract}
We prove that there is no set $\{a,b,c\}\subset\C[X]$ of distinct nonzero
polynomials, not all constant and none equal to $1$, for which
\[
  a+1,\; b+1,\; c+1,\; ab+1,\; ac+1,\; bc+1,\; abc+1
\]
are all squares in $\C[X]$. This extends the corresponding result over
$\R[X]$ obtained by the second author and the proof does not rely on the regularity theorem for Diophantine quadruples in $\R[X]$.
Along the way we show that every Diophantine quadruple $\{1,a,b,c\}$ in
$\C[X]$ with at least one nonconstant entry and
$\deg a\leq\deg b\leq\deg c\leq\deg a+\deg b$ is regular. More generally, for any integral domain $A$, we determine
all triples of distinct nonzero polynomials in $A[X]$,
not all constant and none equal to $1$, for which the
seven expressions above are squares in $A[X]$. There are none unless the characteristic of $A$ is $2$, $3$ or
$7$. In characteristic $7$ they are exactly the sets
$\{x^2-1,\,2x^2-1,\,4x^2-1\}$ for some nonconstant $x\in A[X]$, in characteristic $3$ exactly the sets
$\{w^2-1,\,(w+1)^2-1,\,(w^2+w+1)^2-1\}$ for some nonconstant $w\in A[X]$, and in characteristic $2$ exactly
the triples of squares.
\end{abstract}



\section{Introduction}

A set of $m$ distinct positive integers in which $xy+1$ is a perfect square
for any two distinct elements $x,y$ is called a \emph{Diophantine
$m$-tuple}. The central questions are how large a Diophantine tuple can be and whether a given tuple can be extended. These questions have a long history and have inspired numerous
generalizations, obtained, for example, by considering other rings or by
modifying the required square conditions; see \cite{Dujella-book}. One recent
variation is the notion of an exotic Diophantine triple, introduced by
Dujella, Kazalicki and Petri\v{c}evi\'c \cite{DKP}, in which seven square
conditions are imposed on three numbers. Polynomial variants of the problem of Diophantus have
attracted considerable attention; see, for instance,
\cite{Dujella-Fuchs,Dujella-Luca,DJ}. In this paper we study exotic
Diophantine triples in polynomial rings, with particular emphasis on
$\C[X]$.

Throughout the paper, all rings are commutative with $1$, and a \emph{square}
in a ring $\mathcal R$ is the square of an element of $\mathcal R$. For a nonzero polynomial $f$ we write $\lc{f}$ for its
leading coefficient and $\deg f$ for its degree.

\begin{definition}\label{def:exotic}
Let $\mathcal R$ be a commutative ring with $1$.
\begin{itemize}
\item[(a)] A set of $m$ distinct nonzero
elements of $\mathcal R$ is called a
\emph{Diophantine $m$-tuple in $\mathcal R$} if the product of any two of its
distinct elements, increased by $1$, is a square in $\mathcal R$.
\item[(b)] Three distinct nonzero elements $a,b,c\in\mathcal R$ form an
\emph{exotic Diophantine triple} $\{a,b,c\}$ in $\mathcal R$ if each of
\begin{equation}\label{eq:seven}
  a+1,\quad b+1,\quad c+1,\quad ab+1,\quad ac+1,\quad bc+1,\quad abc+1
\end{equation}
is a square in $\mathcal R$.
\end{itemize}
\end{definition}

Thus, if none of $a,b,c$ is equal to $1$, then $\{a,b,c\}$ is an exotic
Diophantine triple in $\mathcal R$ if and only if $\{1,a,b,c\}$ is a
Diophantine quadruple in $\mathcal R$ for which $abc+1$ is also a square.
Dujella, Kazalicki and Petri\v{c}evi\'c \cite{DKP} proved that infinitely many
exotic Diophantine triples exist in $\Q$, while none exists in the positive
integers. The related four-square condition, in which only $ab+1$, $ac+1$,
$bc+1$ and $abc+1$ are required to be squares, was studied by Dujella and
Szalay \cite{DS} over $\Z$ and by Jurasi\'c \cite{J4} over $\R[X]$. In both
settings infinitely many triples exist.

We shall use the standard \textit{regular extensions} of a Diophantine triple 
$\{a,b,c\}$. Let $\mathcal R$ be an integral domain and let $\{a,b,c\}$
be a Diophantine triple in $\mathcal R$, with
\[
  ab+1=r^2,\qquad ac+1=s^2,\qquad bc+1=t^2 .
\]
The elements
\begin{equation}\label{eq:extensions}
  d_\pm=a+b+c+2abc\pm2rst
\end{equation}
are \emph{regular extensions} of $\{a,b,c\}$. They satisfy
\begin{equation}\label{eq:extsquares}
  ad_\pm+1=(at\pm rs)^2,\qquad
  bd_\pm+1=(bs\pm rt)^2,\qquad
  cd_\pm+1=(cr\pm st)^2,
\end{equation}
so that $\{a,b,c,d_\pm\}$ is a Diophantine quadruple whenever
$d_\pm\notin\{0,a,b,c\}$, and
\begin{equation}\label{eq:dpdm}
  d_+d_-=a^2+b^2+c^2-2ab-2ac-2bc-4.
\end{equation}
A Diophantine quadruple $\{a,b,c,d\}$ in $\mathcal R$ is called
\emph{regular} if $d=d_+$ or $d=d_-$. Since
$d_++d_-=2(a+b+c+2abc)$, it follows from \eqref{eq:extensions} and
\eqref{eq:dpdm} that the expression $(a+b-c-d)^2-4(ab+1)(cd+1)$ factors as
$(d-d_+)(d-d_-)$, for every $d\in\mathcal R$. Hence
$\{a,b,c,d\}$ is regular if and only if
\begin{equation}\label{eq:regular}
  (a+b-c-d)^2=4(ab+1)(cd+1).
\end{equation}
The difference of the two sides of \eqref{eq:regular} is
$a^2+b^2+c^2+d^2-2(ab+ac+ad+bc+bd+cd)-4abcd-4$, so this expression is
symmetric in $a,b,c,d$, and regularity does not depend on the labelling of
the four elements.

The infinite family from \cite{DKP} is obtained from the rational points of the
elliptic curve $y^2=x^3-111x+450$ and consists of exotic triples for which
the quadruple $\{1,a,b,c\}$ is regular. Irregular rational examples occur as
well: in $32$ of the $56$ exotic triples found in the numerical search from
\cite{DKP}, the quadruple $\{1,a,b,c\}$ is not regular.

Over $\C[X]$, there are two types of exotic Diophantine
triples that we shall exclude from our investigation. Since every complex
number is a square, any three distinct nonzero constant polynomials form an
exotic Diophantine triple. Moreover, if the entry $1$ is allowed, then for
every nonconstant
$k\in\C[X]$ the set
\begin{equation}\label{eq:sharp1}
  \{\,k^2-1,\ (k+1)^2-1,\ 1\,\}
\end{equation}
is an exotic Diophantine triple in $\C[X]$ (cf.\ \cite{JR}), because
$(k^2-1)\bigl((k+1)^2-1\bigr)+1=(k^2+k-1)^2$. We therefore restrict our
attention to triples with at least one nonconstant entry and with no entry
equal to $1$. Our first result says that no such triple exists over $\C[X]$.

\begin{theorem}\label{thm:main}
There do not exist distinct nonzero polynomials $a,b,c\in\C[X]$, not all
constant and none equal to $1$, such that
\[
  a+1,\quad b+1,\quad c+1,\quad ab+1,\quad ac+1,\quad bc+1,\quad abc+1
\]
are all squares in $\C[X]$.
\end{theorem}

Over $\R[X]$, the statement of Theorem~\ref{thm:main} was proved by the
second author in \cite{JR}, using the theorem of Filipin and Jurasi\'c
\cite{FJ} that every Diophantine quadruple in $\R[X]$ with a nonconstant
element is regular. The proof
of that theorem makes essential use of the ordering of $\R[X]$, and its
conclusion does not extend to $\C[X]$. Regularity also holds over 
$\Z[i][X]$ and in $\Q(i)[X]$ \cite{FJ2,BJ}. Dujella
and Jurasi\'c \cite{DJ} showed that for every nonconstant $p\in\C[X]$ the set
 $$ D_p=\Bigl\{\tfrac{\sqrt{-3}}{2},\ \ -\tfrac{2\sqrt{-3}}{3}\,(p^2-1),\ \
  \tfrac{-3+\sqrt{-3}}{3}\,p^2+\tfrac{2\sqrt{-3}}{3},\ \
  \tfrac{3+\sqrt{-3}}{3}\,p^2+\tfrac{2\sqrt{-3}}{3}\Bigr\}$$
is an irregular Diophantine quadruple in $\C[X]$ for either choice of $\sqrt{-3}$, provided the same choice is used throughout the formula.
 What remains
true over $\C[X]$ is the following gap principle \cite[Lemma~5]{DJ}: if
$\{a,b,c,d\}$ is a Diophantine quadruple in $\C[X]$, not all of whose
elements are constant, with
$\deg a\le\deg b\le\deg c\le\deg d$ and different from all the sets $D_p$,
then
\begin{equation}\label{eq:gap}
  d=d_+ \qquad\text{or}\qquad \deg d\ge\frac{3\deg b+5\deg c}{2},
\end{equation}
where $d_+$ denotes the regular extension of $\{a,b,c\}$ of larger degree.

Thus the argument of \cite{JR} can be carried over to $\C[X]$ only if the
degrees of the entries of an exotic triple can be suitably bounded. The point of
the present paper is that the seventh square condition $abc+1=\square$
provides such a bound: if $\{a,b,c\}$ is an exotic Diophantine triple of
nonconstant polynomials with
$\deg a\leq\deg b\leq\deg c$, then
\[
  \deg c\le\deg a+\deg b
\]
(Proposition~\ref{prop:degbound}). The proof is a polynomial counterpart of
the argument used in \cite{DKP} for positive integers; see
Remark~\ref{rem:DKP}. In this degree range the regularity of $\{1,a,b,c\}$
follows in a few lines from \eqref{eq:extensions}--\eqref{eq:dpdm}
(Propositions~\ref{prop:regular} and \ref{prop:eqtriple}), and the regular case turns out to be
incompatible with $abc+1$ being a square. The resulting proof of
Theorem~\ref{thm:main} uses neither
\cite{FJ} nor \cite{DJ}, and it gives a new proof of the main result of
\cite{JR}.

More generally, we consider polynomial rings over
arbitrary integral domains. The proof of Theorem~\ref{thm:main} uses only
that $\C$ is algebraically closed and that $2$, $3$ and $7$ are nonzero in
$\C$. An analysis of this proof, together with explicit
constructions in the exceptional characteristics, yields the following
complete characterization.

\begin{theorem}\label{thm:char}
Let $A$ be an integral domain and let $a,b,c\in A[X]$ be distinct nonzero
polynomials, not all constant and none equal to $1$.
\begin{itemize}
\item[\textup{(i)}] If $\charop A\notin\{2,3,7\}$, then $\{a,b,c\}$ is not an
exotic Diophantine triple in $A[X]$.
\item[\textup{(ii)}] If $\charop A=7$, then $\{a,b,c\}$ is an exotic
Diophantine triple in $A[X]$ if and only if
\begin{equation}\label{eq:fam7}
  \{a,b,c\}=\{\,x^2-1,\ 2x^2-1,\ 4x^2-1\,\}
  \qquad\text{for some } x\in A[X].
\end{equation}
\item[\textup{(iii)}] If $\charop A=3$, then $\{a,b,c\}$ is an exotic
Diophantine triple in $A[X]$ if and only if
\begin{equation}\label{eq:fam3}
  \{a,b,c\}=\{\,w^2-1,\ (w+1)^2-1,\ (w^2+w+1)^2-1\,\}
  \qquad\text{for some } w\in A[X].
\end{equation}
\item[\textup{(iv)}] If $\charop A=2$, then $\{a,b,c\}$ is an exotic
Diophantine triple in $A[X]$ if and only if $a$, $b$ and $c$ are squares in
$A[X]$.
\end{itemize}
In particular, an exotic Diophantine triple in $A[X]$ having a nonconstant
entry and no entry equal to $1$ exists if and only if
$\charop A\in\{2,3,7\}$.
\end{theorem}

For $A=\C$, part~(i) is Theorem~\ref{thm:main}, and for $A=\R$ it is
\cite[Theorem~1.2]{JR}. Part~(i) applies to every integral domain of
characteristic $0$. In particular, it holds for every field
of characteristic zero and every subring of $\C$ containing $1$, such as
$\Z$, $\Q$ and $\R$. If $2$ is not a square in $A$, then
no exotic Diophantine triple in $A[X]$ contains $1$, because $1+1=2$ would
have to be a square in $A[X]$. In this case the assumption that no entry is
equal to $1$ can be dropped. For $A=\Q$ this was observed in
\cite[Corollary~3.1]{JR}. The simplest instances of \eqref{eq:fam7} and
\eqref{eq:fam3} are
\[
  \{X^2-1,\ 2X^2-1,\ 4X^2-1\}\subset\F_7[X]
  \qquad\text{and}\qquad
  \{X^2-1,\ X^2-X,\ X^4-X^3-X\}\subset\F_3[X],
\]
and $\{X^2,\ X^4,\ X^6\}\subset\F_2[X]$ is an example for part~(iv).
In each of these three characteristics, substituting
nonconstant polynomials of arbitrarily large degree for $X$ in the above
examples gives infinitely many exotic Diophantine triples.

The regularity statement used in the proof does not involve the seventh
square, and we state it separately.

\begin{theorem}\label{thm:regular}
Let $K$ be an algebraically closed field with $\charop K\ne2$.
Let $\{1,a,b,c\}$ be a Diophantine quadruple in $K[X]$ with
at least one nonconstant entry, and assume that
$\deg a\leq\deg b\leq\deg c$. Write
$a=x^2-1$, $b=y^2-1$ with $x,y\in K[X]$, and let $r\in K[X]$ be the square
root of $ab+1$ with $\lc r=\lc{xy}$. If
\[
  \deg c\le\deg a+\deg b,
\]
then one of the following holds:
\begin{itemize}
\item[\textup{(a)}] $\{1,a,b,c\}$ is regular, $\deg c=\deg a+\deg b$, and
\begin{equation}\label{eq:cformula}
  c=(xy+r)^2-1=1+a+b+2ab+2xyr ,
\end{equation}
that is, $c$ is the regular extension of larger degree of the Diophantine
triple $\{1,a,b\}$;
\item[\textup{(b)}] $\charop K=7$ and $\{b,c\}=\{2x^2-1,\ 4x^2-1\}$;
\item[\textup{(c)}] $\charop K=3$ and
$\{a,b,c\}=\{(w-1)^2-1,\ w^2-1,\ (w+1)^2-1\}$ for some $w\in K[X]$.
\end{itemize}
In cases \textup{(b)} and \textup{(c)} the quadruple $\{1,a,b,c\}$ is not
regular. In particular, \textup{(a)} holds whenever
$\charop K\notin\{2,3,7\}$.
\end{theorem}

The assumption that \textit{at least one entry is
nonconstant} is essential. Indeed, any four distinct nonzero elements of $K$
form a Diophantine quadruple in $K[X]$, which in general is not regular.
Under this assumption, $a$, $b$ and $c$ are all nonconstant by
Lemma~\ref{lem:const}(c) below, so that $\lc{r}^2=\lc{xy}^2$ and the
normalization of $r$ makes sense.

By Theorem~\ref{thm:regular}, if $\charop K\notin\{2,3,7\}$, then an irregular
Diophantine quadruple $\{1,a,b,c\}$ in $K[X]$ with at least
one nonconstant entry and $\deg a\le\deg b\le\deg c$ must satisfy
$\deg c>\deg a+\deg b$.
For $K=\mathbb{C}$, more is known: alternative~(a) of
Theorem~\ref{thm:regular} is contained in the gap principle \eqref{eq:gap}
applied to the quadruple $\{1,a,b,c\}$, even under the weaker assumption
$\deg c<\tfrac12(3\deg a+5\deg b)$; note that none of the sets $D_p$ contains
$1$. The proof of \eqref{eq:gap} in \cite{DJ} relies on the theory of Pellian
equations over $\mathbb{C}[X]$. The proof of Theorem~\ref{thm:regular} given below is
short and direct, it works in every characteristic different from $2$, and it
shows that the exceptions in characteristics $3$ and $7$ are genuine.

\paragraph{Organization.}
Section~\ref{sec:prelim} contains preliminaries. In Section~\ref{sec:eqdeg}
we determine the Diophantine quadruples $\{1,a,b,c\}$ in which $a,b,c$ have
the same degree. Section~\ref{sec:degbound} is devoted to the degree bound,
Section~\ref{sec:regular} to Theorem~\ref{thm:regular}, and
Section~\ref{sec:proof} to the proofs of Theorems~\ref{thm:main}
and~\ref{thm:char}.

\paragraph{Notation and conventions.}
Throughout Sections~\ref{sec:prelim}--\ref{sec:proof}, for
nonzero polynomials $a,b,c$, we use the notation
\[
  \alpha:=\deg a,\qquad \beta:=\deg b,\qquad \gamma:=\deg c .
\]
Whenever a triple $\{a,b,c\}$ as in Theorem~\ref{thm:main} is under
discussion, we label its entries so that $\alpha\le\beta\le\gamma$.

\section{Preliminaries}\label{sec:prelim}

Throughout Sections~\ref{sec:prelim}--\ref{sec:regular}, and in
Proposition~\ref{prop:anyK}, $K$ denotes an algebraically closed field of
characteristic different from $2$. The reader interested only in
Theorem~\ref{thm:main} may take $K=\C$. We fix the element $\sqrt2\in K$ with $(\sqrt2)^2=2$, and we put
\[
  \rho=1+\sqrt2,\qquad
  \E=\{\rho,\,-\rho,\,\rho^{-1},\,-\rho^{-1}\}=\{\pm\sqrt2\pm1\},
\]
where $\rho^{-1}=\sqrt2-1$.

\begin{lemma}\label{lem:const}
\begin{itemize}
\item[\textup{(a)}] Let $g,h\in K[X]$ be such that $g^2-h^2$ is a nonzero
constant. Then $g$ and $h$ are constant.
\item[\textup{(b)}] Let $f\in K[X]$ be nonconstant and let
$k\in K\setminus\{0,1\}$. Then $f+1$ and $kf+1$ are not both squares in
$K[X]$.
\item[\textup{(c)}] If $\{1,a,b,c\}$ is a
Diophantine quadruple in $K[X]$ and not all of $a,b,c$ are constant, then
$a,b,c$ are all nonconstant. In
particular, all entries of an exotic Diophantine triple in $K[X]$ with a
nonconstant entry and no entry equal to $1$ are nonconstant.
\end{itemize}
\end{lemma}

\begin{proof}
(a) Since $(g-h)(g+h)$ is a nonzero constant, both factors are nonzero
constants. Hence $2g=(g+h)+(g-h)$ and $2h=(g+h)-(g-h)$ are constant, and so
are $g$ and $h$.

(b) This is proved as in \cite[Lemma~2.1]{JR}. If $f+1=x^2$ and $kf+1=y^2$,
choose $\ell\in K$ with $\ell^2=k$. Then
$y^2-(\ell x)^2=1-k\in K\setminus\{0\}$, so $\ell x$ is constant by~(a).
Hence $x$ and $f=x^2-1$ are constant, a contradiction.

(c) Suppose that one of $a,b,c$ is a constant $k$.
Since $\{1,a,b,c\}$ is a Diophantine quadruple, we have
$k\notin\{0,1\}$. By hypothesis, at least one of the
remaining two polynomials, say $f$, is nonconstant.
Then $f+1$ and $kf+1$ are both squares, contradicting~(b).
\end{proof}

\begin{lemma}\label{lem:parity}
Let $a,b,c\in K[X]$ be nonconstant and suppose that $a+1$, $b+1$ and $c+1$
are squares in $K[X]$. Then their degrees $\alpha,\beta,\gamma$ are even and
positive. If, in addition, $ab+1$, $ac+1$, $bc+1$ and
$abc+1$ are squares, then their square roots have degrees
\[
  \frac{\alpha+\beta}{2},\quad \frac{\alpha+\gamma}{2},\quad
  \frac{\beta+\gamma}{2},\quad \frac{\alpha+\beta+\gamma}{2}.
\]
\end{lemma}

\begin{proof}
If $a+1=x^2$ with $x\in K[X]$, then $x$ is nonconstant and
$\alpha=\deg(a+1)=2\deg x$. The same applies to $b$ and $c$. The degrees of
the remaining square roots are half the degrees of $ab$, $ac$, $bc$ and
$abc$, which are $\alpha+\beta$, $\alpha+\gamma$, $\beta+\gamma$ and
$\alpha+\beta+\gamma$.
\end{proof}

Each of the four assertions about $ab+1$, $ac+1$, $bc+1$ and $abc+1$ in
Lemma~\ref{lem:parity} uses only the corresponding square condition. We shall
also freely use the analogous facts about leading coefficients: if
$f\in K[X]$ is nonconstant and $f+1=x^2$ with $x\in K[X]$, then
$\lc f=\lc{x}^2$, and if $a,b\in K[X]$ are nonconstant and $ab+1=r^2$ with
$r\in K[X]$, then $\lc{r}^2=\lc a\lc b$.

In Section \ref{sec:eqdeg}, we use the following lemma to compare ratios of leading coefficients in the equal-degree case and to identify the exceptional case in characteristic $7$.

\begin{lemma}\label{lem:rho}
\begin{itemize}
\item[\textup{(i)}] The elements $\rho-1$, $\rho+1$, $\rho^2-1$ and
$\rho^2+1$ of $K$ are nonzero. Consequently $1,-1\notin\E$, and
$\mu^2\ne1$ for every $\mu\in\E$.
\item[\textup{(ii)}] We have $\rho^3\in\{1,-1\}$ if and only if
$\charop K=7$. In this case $\{\rho^2,\rho^{-2}\}=\{2,4\}$.
\end{itemize}
\end{lemma}

\begin{proof}
(i) Since $\rho^2=2\rho+1$, we have
\[
  \rho-1=\sqrt2,\qquad \rho+1=\sqrt2\,\rho,\qquad \rho^2-1=2\rho,\qquad
  \rho^2+1=2\sqrt2\,\rho,
\]
and these are nonzero because $2\ne0$ in $K$. The elements of $\E$ are
$\pm\rho^{\pm1}$, which gives the remaining assertions.

(ii) From $\rho-\rho^{-1}=2$ we get
$\rho^3-\rho^{-3}=(\rho-\rho^{-1})^3+3(\rho-\rho^{-1})=14$, that is,
$\rho^6-1=14\rho^3$. As $2\ne0$ in $K$, we have $\rho^6=1$ if and only if
$7=0$ in $K$. If $\charop K=7$, then $\sqrt2=\pm3$, so $\rho\in\{4,5\}$ and
$\rho^2\in\{2,4\}$; since $2\cdot4=1$, the element $\rho^{-2}$ is the other
element of $\{2,4\}$.
\end{proof}

\section{Entries of equal degree}\label{sec:eqdeg}

The following lemma extends \cite[Lemma~2.3]{JR} from $\R[X]$ to $K[X]$.
In contrast to the real case, over $K[X]$ the leading
terms of $p^2$ and $q^2$ may cancel. Assertion~(a)
excludes this possibility under the hypotheses of
the lemma.

\begin{lemma}\label{lem:eqdeg}
Let $p,q\in K[X]$ be nonconstant polynomials with $\deg p=\deg q=n$, and
suppose that
  $$(p^2-1)(q^2-1)+1=h^2$$
for some $h\in K[X]$. Choose the sign of $h$ so that $\lc{h}=\lc{pq}$, and put $\lambda=pq-h$. Then the following hold.
\begin{itemize}
\item[\textup{(a)}] $\lc{q}^2\neq-\lc{p}^2$, so that $\deg(p^2+q^2)=2n$.
\item[\textup{(b)}]  $\lambda^2\in\{1,2\}$ and
\begin{equation}\label{eq:lambda}
  p^2+q^2-2\lambda pq=2-\lambda^2 .
\end{equation}
\item[\textup{(c)}] If $\lambda^2=1$, then $q=\lambda p+\delta$ for some $\delta\in\{1,-1\}$. 

If $\lambda^2=2$, then $q=(\lambda+\delta) p$, for some $\delta\in\{1,-1\}$, in which case $\lambda+\delta\in \E$.
\end{itemize}
In particular, $\lc q/\lc p\in\{1,-1\}\cup\E$. If $\lc q=\lc p$, then
$q=p+\delta$ with $\delta\in\{1,-1\}$; if $\lc q\ne\pm\lc p$, then $q=\mu p$
with $\mu\in\E$.
\end{lemma}

\begin{proof}
We have $h^2=p^2q^2-p^2-q^2+2$, so $\deg h=2n$ and $\lc{h}^2=\lc{pq}^2$. Thus the sign of $h$ can be chosen as stated. Then
\begin{equation}\label{eq:hfact}
  (pq-h)(pq+h)=p^2+q^2-2,\qquad \deg(pq+h)=2n .
\end{equation}

Since the right-hand side is either zero or has degree at most $2n$, it follows that $\lambda=pq-h\in K$.  Substituting $h=pq-\lambda$
into the equation for $h^2$ gives \eqref{eq:lambda}, that
is,
\begin{equation}\label{eq:qlp}
(q-\lambda p)^2=(\lambda^2-1)p^2+2-\lambda^2.
\end{equation}

If $\lambda^2\notin\{1,2\}$, choose $\mu\in K$ with $\mu^2=\lambda^2-1\ne0$. By \eqref{eq:qlp},
$$(q-\lambda p)^2-(\mu p)^2=2-\lambda^2\ne0.$$
Lemma \ref{lem:const}(a) implies that $\mu p$ is constant, a contradiction. Hence $\lambda^2\in\{1,2\}$, proving (b).

If $\lambda^2=1$, then \eqref{eq:qlp} gives $(q-\lambda p)^2=1$, so that $q=\lambda p\pm1$. If $\lambda^2=2$, then $(q-\lambda p)^2=p^2$, so that $q=(\lambda\pm1)p$, where $\lambda\pm1\in \E$. This proves (c).

Finally, since $\lambda\ne0$, \eqref{eq:hfact} yields
$$\deg(p^2+q^2-2)=2n.$$
Consequently, the leading terms of \(p^2\) and \(q^2\) cannot cancel, which proves (a).

The remaining assertions follow from (c) and Lemma~\ref{lem:rho}(i): in the
case $\lambda^2=1$ we have $\lc q=\lambda\lc p$ with $\lambda=\pm1$, and in
the case $\lambda^2=2$ we have $\lc q=\mu\lc p$ with
$\mu\in\E$, so that $\mu\ne\pm1$.
\end{proof}

The next proposition classifies Diophantine quadruples $\{1,a,b,c\}$ in which $a,b,c$ are nonconstant polynomials of equal degree. It requires
only six of the seven square conditions in~\eqref{eq:seven}.

\begin{proposition}\label{prop:eqtriple}
Let $a,b,c\in K[X]$ be distinct nonconstant polynomials of the same degree
such that
\[
  a+1,\quad b+1,\quad c+1,\quad ab+1,\quad ac+1,\quad bc+1
\]
are all squares in $K[X]$, and write $a=x^2-1$ with $x\in K[X]$. Then one of
the following holds:
\begin{itemize}
\item[\textup{(i)}] $\charop K=7$ and
$\{b,c\}=\{2x^2-1,\ 4x^2-1\}$.
In this case $abc+1=x^6$.
\item[\textup{(ii)}] $\charop K=3$ and
$\{a,b,c\}=\{(w-1)^2-1,\ w^2-1,\ (w+1)^2-1\}$
for some nonconstant $w\in K[X]$.
In this case $abc+1$ is not a square in $K[X]$.
\end{itemize}
In particular, no such polynomials exist if $\charop K\notin\{3,7\}$.
\end{proposition}

\begin{proof}
Write $b=y^2-1$ and $c=z^2-1$, with $y,z\in K[X]$. By
Lemma~\ref{lem:parity}, the polynomials $x,y,z$ are nonconstant
and have the same degree, and Lemma~\ref{lem:eqdeg} applies to each
of the pairs $(x,y)$, $(x,z)$ and $(y,z)$, for any choice of the
signs of $x,y,z$.

\emph{Case 1: at least two of $\lc x,\lc y,\lc z$ agree up to sign.}
Suppose that exactly two agree up to sign. By Lemma~\ref{lem:eqdeg},
the two corresponding polynomials are scalar multiples of the third.
Since their leading coefficients agree up to sign, so do the
polynomials themselves, contradicting the distinctness of $a,b,c$.

Hence, changing the signs of $y$ and $z$ if necessary, we may assume
that $\lc x=\lc y=\lc z$. By Lemma~\ref{lem:eqdeg}, both $y$ and $z$
belong to $\{x-1,x+1\}$. Since $y\ne z$, interchanging $y$ and $z$
if necessary, we obtain
\begin{equation}\label{eq:zy}
  y=x-1,\qquad z=x+1.
\end{equation}
Applying Lemma~\ref{lem:eqdeg} to $(y,z)$, we get
$z-y\in\{1,-1\}$. Since $z-y=2$ by \eqref{eq:zy}, it follows that
$2=-1$ in $K$, that is, $\charop K=3$. Taking $w=x$, we obtain
 $$ \{a,b,c\}=\{(w-1)^2-1,\ w^2-1,\ (w+1)^2-1\}.$$
Moreover, since $(w-1)^2-1=w(w+1)$ and $(w+1)^2-1=w(w-1)$,
we have
$$  abc=w^2(w^2-1)^2=(w^3-w)^2.$$
If $abc+1=g^2$ for some $g\in K[X]$, then $g^2-(w^3-w)^2=1$,
and Lemma~\ref{lem:const}(a) implies that $w^3-w$ is constant.
This is impossible, since $w$ is nonconstant. This proves~(ii).

\emph{Case 2: no two of $\lc x,\lc y,\lc z$ agree up to sign.}
By Lemma~\ref{lem:eqdeg}, we have $y=\mu_1x$ and $z=\mu_2x$
for some $\mu_1,\mu_2\in\E$. Since $\mu_1\ne\pm\mu_2$ and
$\E=\{\pm\rho,\pm\rho^{-1}\}$, interchanging $y$ and $z$ and
changing their signs if necessary, we may assume that
 $$ y=\rho x,\qquad z=\rho^{-1}x.$$
Applying Lemma~\ref{lem:eqdeg} to $(z,y)$, we obtain
$\rho^2=\lc y/\lc z\in\E$. Since $\rho\ne\pm1$ by
Lemma~\ref{lem:rho}(i), we must have $\rho^2=\pm\rho^{-1}$,
and hence $\rho^3=\pm1$.

By Lemma~\ref{lem:rho}(ii), $\charop K=7$ and
$\{\rho^2,\rho^{-2}\}=\{2,4\}$. Therefore
 $$ \{b,c\}=\{2x^2-1,\ 4x^2-1\}.$$
A direct computation in characteristic $7$ gives
  $$abc+1=(x^2-1)(2x^2-1)(4x^2-1)+1=x^6.$$
This proves~(i).
\end{proof}

\section{A degree bound from the seventh square}\label{sec:degbound}

\begin{lemma}\label{lem:div}
Let $x,y\in K[X]$ be nonconstant polynomials with $m:=\deg x\le n:=\deg y$. Put
\[
  a=x^2-1,\qquad b=y^2-1,
\]
and let $r\in K[X]$ satisfy $r^2=ab+1$ and $\lc r=\lc{xy}$. Then the
following assertions hold:
\begin{enumerate}
\item[\textup{(i)}] $\deg(xy+r)=m+n$,
$\deg(xy-r)=n-m$ and $\lc{xy+r}=2\lc{r}$.
\item[\textup{(ii)}] If
\begin{equation}\label{eq:rdiv}
  r\mid a+b-\tfrac12 ,
\end{equation}
then $\charop K=3$, $m=n$ and $(xy-r)^2=-1$. In particular, $r\nmid a+b-\tfrac12$ if $\charop K\ne3$.
\end{enumerate}
\end{lemma}

\begin{proof}
(i) Since
\[
  r^2=ab+1=x^2y^2-x^2-y^2+2,
\]
we have $\deg r=m+n$. By the choice of the leading
coefficient of $r$, we obtain
\[
  \deg(xy+r)=m+n,\qquad \lc{xy+r}=2\lc{r}.
\]
Put $L=xy-r$. Then
\begin{equation}\label{eq:LU}
L(xy+r)=x^2+y^2-2=a+b. 
\end{equation}
If $m<n$, then clearly $\deg(a+b)=2n$.
If $m=n$, the same conclusion follows from assertion~(a)
of Lemma~\ref{lem:eqdeg}, applied to $(p,q)=(x,y)$, since the leading
terms of $x^2$ and $y^2$ cannot cancel.
Consequently,
\begin{equation}\label{eq:degL}
  \deg L=n-m.
\end{equation}

(ii) Assume that \eqref{eq:rdiv} holds. Since $a+b=L(L+2r)$ by
\eqref{eq:LU}, we obtain
\begin{equation}\label{eq:Ldiv}
  r\mid L^2-\tfrac12 .
\end{equation}
On the other hand, since
$$a\left(a+b-\frac12\right)=r^2+a^2-\frac12a-1,$$
condition \eqref{eq:rdiv} implies that
$$r\mid a^2-\frac12a-1.$$
Comparing degrees, we obtain $m+n\leq4m$, so that $n\leq3m$.

Suppose that $n=3m$. Since $r\mid a^2-\tfrac12a-1$ and both
polynomials have degree $4m$, we have
 $$ r=\kappa\bigl(a^2-\tfrac12a-1\bigr)$$
for some $\kappa\in K\setminus\{0\}$. Moreover, $a\mid r^2-1$
and $r\equiv-\kappa\pmod a$, so $a\mid\kappa^2-1$.
As $a$ is nonconstant, $\kappa^2=1$, and consequently
$$  y^2=b+1=\frac{r^2-1}{a}+1=(a+1)(a-1)^2+1-\tfrac34a.$$
Using $a+1=x^2$, we obtain
 $$ \bigl(y-x(a-1)\bigr)\bigl(y+x(a-1)\bigr) =1-\tfrac34a.$$
The right-hand side is nonzero and has degree at most $2m$.
On the other hand, since the sum of the two factors on the left
is $2y$, at least one of them has degree $3m$. Thus the left-hand
side has degree at least $3m>2m$, a contradiction.

Hence $n<3m$, so that
 $$ 2\deg L=2(n-m)<m+n=\deg r.$$
It follows from \eqref{eq:Ldiv} that $L^2=\tfrac12$.
Thus $L$ is constant, and \eqref{eq:degL} gives $m=n$.
By Lemma~\ref{lem:eqdeg}(b), applied to $(p,q)=(x,y)$ and $h=r$,
we have $L^2\in\{1,2\}$. Since $\tfrac12\ne1$, we obtain
$\tfrac12=2$, and hence $\charop K=3$ and $L^2=-1$,
as claimed.
\end{proof}

\begin{proposition}\label{prop:degbound}
Let $a,b,c\in K[X]$ be nonconstant polynomials with
$\alpha\le\beta\le\gamma$. If
\[
  a+1,\quad b+1,\quad c+1,\quad ab+1,\quad ac+1,\quad bc+1,\quad abc+1
\]
are squares in $K[X]$, then
\begin{equation}\label{eq:degbound}
  \gamma\le\alpha+\beta .
\end{equation}
\end{proposition}

\begin{proof}
Write $a=x^2-1$ and $b=y^2-1$ with $x,y\in K[X]$, and choose
$r,s,t,z,u\in K[X]$ such that
\[
  r^2=ab+1,\quad s^2=ac+1,\quad t^2=bc+1,\quad z^2=c+1,\quad u^2=abc+1 .
\]
Since $\lc{r}^2=\lc{xy}^2$ and
\[
  \lc{zu}^2=\lc{st}^2=\lc{rc}^2=\lc{a}\lc{b}\lc{c}^2,
\]
we may choose the signs of $r$, $s$ and $u$ so that
\[
  \lc r=\lc{xy}\qquad\text{and}\qquad \lc{zu}=\lc{st}=\lc{rc} .
\]
Moreover, according to Lemma~\ref{lem:parity} we have
$\deg(zu)=\deg(st)=\deg(rc)=\gamma+\tfrac{\alpha+\beta}{2}$.

Suppose, contrary to the assertion, that
\begin{equation}\label{ineq:gamma}
  \gamma>\alpha+\beta ,
\end{equation}
and put
\[
  P=(a-1)(b-1),\qquad\text{so that}\qquad
  \deg P=\alpha+\beta,\quad \lc P=\lc a\lc b .
\]

\emph{Step 1.} We show that
\begin{equation}\label{eq:M}
  2r(zu-st)=P+\tfrac12 .
\end{equation}
To prove this we determine the degree and the leading coefficient of
\[
  f=(zu-st)(zu+st-2rc) .
\]
First,
\begin{equation}\label{eq:zust}
  (zu-st)(zu+st)=(c+1)(abc+1)-(ac+1)(bc+1)=c(a-1)(b-1)=cP .
\end{equation}
Since $\lc{zu}=\lc{st}$, we have
$\deg(zu+st)=\gamma+\tfrac{\alpha+\beta}{2}$ and $\lc{zu+st}=2\lc{zu}$.
Consequently,
\[
  \deg(zu-st)=\frac{\alpha+\beta}{2},\qquad
  \lc{zu-st}=\frac{\lc{c}\lc{P}}{2\lc{zu}} .
\]
Next, using the five square equations, we obtain
\[
  (zu+st-2rc)(zu+st+2rc)=-4c^2+2c(a+1)(b+1)+4-(zu-st)^2 .
\]
By \eqref{ineq:gamma}, the right-hand side has degree $2\gamma$ and leading
coefficient $-4\lc{c}^2$. On the other hand,
$\deg(zu+st+2rc)=\gamma+\tfrac{\alpha+\beta}{2}$ and
$\lc{zu+st+2rc}=4\lc{zu}$. It follows that
\[
  \deg(zu+st-2rc)=\gamma-\frac{\alpha+\beta}{2},\qquad
  \lc{zu+st-2rc}=-\frac{\lc{c}^2}{\lc{zu}} .
\]
Therefore $\deg f=\gamma$. But, by \eqref{eq:zust},
\[
  f=(zu-st)(zu+st)-2rc(zu-st)=c\bigl(P-2r(zu-st)\bigr),
\]
and since $\deg f=\deg c$, the polynomial $P-2r(zu-st)$ is a nonzero
constant. Comparing leading coefficients, we obtain
\[
  P-2r(zu-st)=\frac{\lc{f}}{\lc{c}}
  =\frac{\lc{zu-st}\lc{zu+st-2rc}}{\lc{c}}
  =-\frac{\lc{c}^2\lc{P}}{2\lc{zu}^2}
  =-\frac12,
\]
where the last equality follows from
$\lc{zu}^2=\lc{a}\lc{b}\lc{c}^2=\lc{P}\lc{c}^2$. This proves \eqref{eq:M}.

\emph{Step 2.} Since
 $$ P+\tfrac12=(a-1)(b-1)+\tfrac12=r^2-\bigl(a+b-\tfrac12\bigr),$$
equation \eqref{eq:M} shows that $r\mid a+b-\tfrac12$. By
Lemma~\ref{lem:div}(ii), this is impossible if $\charop K\ne3$, which proves
the proposition in that case. 

\emph{Step 3.} It remains to derive a contradiction when
$\charop K=3$. In
this case $2=-1$ and $\tfrac12=-1$. By Lemma~\ref{lem:div}(ii),
 $$ \lambda:=xy-r \quad\text{is a constant with }\lambda^2=-1.$$
Put $D=zu-st$. Since
 $$ a+b=(xy-r)(xy+r)=\lambda(\lambda+2r) =\tfrac12+2\lambda r,$$
equation  \eqref{eq:M} gives
 $$ 2rD=P+\tfrac12=r^2-2\lambda r,$$
and hence
 $$ D=-r-\lambda=-xy.$$

Moreover, $P=2rD-\frac12=-rD+1$, so that $\gcd(D,P)=1$. Since
$D(zu+st)=cP$ by \eqref{eq:zust}, we obtain $D\mid c$.
Write $c=Dw$ with $w\in K[X]$. Then
\[
  wP=zu+st=D+2st=D-st,
\]
and consequently
\[
  (D-wP)^2=(ac+1)(bc+1)=(aDw+1)(bDw+1).
\]
Expanding and collecting terms in $w$, we obtain
\[
  (P^2-abD^2)w^2+D(P-a-b)w+D^2-1=0.
\]
Now
\[
  P-a-b=(a+1)(b+1)=D^2
\]
and
$$  P^2-abD^2=(1-rD)^2-(r^2-1)D^2 =1+D(r+D)=1-\lambda D.$$
Thus
\begin{equation}\label{eq:Dw}
  (1-\lambda D)w^2+D^3w+D^2-1=0.
\end{equation}

Since $\deg(D^3w)>\deg(D^2-1)$, the first two terms in
\eqref{eq:Dw} must have the same degree. Hence
 $$ \deg D+2\deg w=3\deg D+\deg w,$$
so that $\deg w=2\deg D$. On the other hand,
\eqref{eq:Dw} implies that $w\mid D^2-1$. Therefore
$w=\kappa(D^2-1)$ for some $\kappa\in K\setminus\{0\}$.
Substituting into \eqref{eq:Dw} and dividing by $D^2-1$,
we obtain
$$  \kappa^2(1-\lambda D)(D^2-1)+\kappa D^3+1=0.$$
This is impossible, since $D$ is nonconstant and the
coefficient of $D^2$ is $\kappa^2\ne0$.
\end{proof}

\begin{remark}\label{rem:DKP}
The proof of Proposition~\ref{prop:degbound} is inspired by the
proof of \cite[Theorem~2]{DKP}. In the integer case, the authors
assume that $\{a,b,c\}$ is an exotic Diophantine triple of positive
integers with $1<a<b<c$. Since $\{1,a,b,c\}$ is a Diophantine
quadruple, \cite[Lemma~14]{D01} gives $c\geq 4ab$. Equality is
impossible, since then $abc+1=(2ab)^2+1$.
Using the gap $c>4ab$, they obtain the estimates
\[
  (a-1)(b-1)<M<(a-1)(b-1)+\tfrac12,
\]
where $M=2r(zu-st)$, contradicting the integrality of $M$.

Over $K[X]$, the assumption \eqref{ineq:gamma} plays the role of
the gap. Comparing degrees and leading coefficients yields the
exact identity
\[
  M=(a-1)(b-1)+\tfrac12
\]
of \eqref{eq:M}. This leads to a contradiction by
Lemma~\ref{lem:div}(ii) if $\charop K\ne3$, while an additional
argument is needed in characteristic~$3$.

There is, however, an important difference: the polynomial analogue of the
gap $c>4ab$ is false. For every Diophantine triple $\{1,a,b\}$ in $K[X]$
with $a,b$ nonconstant, the regular extension \eqref{eq:cformula} has degree
exactly $\deg a+\deg b$. Hence \eqref{ineq:gamma} cannot be assumed, and the
complementary range $\gamma\le\alpha+\beta$ has to be treated separately.
This is done in Sections~\ref{sec:regular} and~\ref{sec:proof}.
\end{remark}

\section{Regularity in the relevant degree range}\label{sec:regular}

\begin{proposition}\label{prop:regular}
Let $a,b,c\in K[X]$ be distinct nonconstant polynomials with
$\alpha\le\beta\le\gamma\le\alpha+\beta$ such that $\{1,a,b,c\}$ is a
Diophantine quadruple in $K[X]$. Then exactly one of the following holds:
\begin{itemize}
\item[\textup{(A)}] $\alpha=\beta=\gamma$, and $\{1,a,b,c\}$ is not regular;
\item[\textup{(B)}] $\gamma=\alpha+\beta$, and $\{1,a,b,c\}$ is regular.
\end{itemize}
\end{proposition}

\begin{proof}
Choose $r,s,t\in K[X]$ with $r^2=ab+1$, $s^2=ac+1$ and $t^2=bc+1$. Since
$\lc{rst}^2=\lc{abc}^2$, we may assume, changing the sign of one of them if
necessary, that $\lc{rst}=\lc{abc}$. Let $d_\pm$ be the regular extensions
\eqref{eq:extensions} of $\{a,b,c\}$. Since $2abc$ and $2rst$ have the same
degree $\alpha+\beta+\gamma$ and the same leading coefficient, and since
$\deg(a+b+c)\le\gamma<\alpha+\beta+\gamma$, we get
\begin{equation}\label{eq:degdplus}
  \deg d_+=\alpha+\beta+\gamma .
\end{equation}

\emph{Case 1: $d_-=0$.} Then \eqref{eq:dpdm} gives
$(a+b-c)^2=4(ab+1)=4r^2$, so
\begin{equation}\label{eq:cab}
  c=a+b\pm2r .
\end{equation}
Since $\deg(a+b)\le\beta$ and $\deg r=\tfrac{\alpha+\beta}{2}\le\beta$, this
forces $\gamma\le\beta$, and hence $\gamma=\beta$. We claim that
$\alpha=\beta$. Suppose that $\alpha<\beta$. Then
$\alpha<\tfrac{\alpha+\beta}{2}$, and \eqref{eq:cab} gives
\begin{equation}\label{eq:cb}
  \deg(c-b)=\deg(a\pm2r)=\tfrac{\alpha+\beta}{2} .
\end{equation}
Since $\deg(c-b)<\beta=\deg b=\deg c$, we have
$\lc b=\lc c$. Write $b=y^2-1$ and $c=z^2-1$,
choosing the sign of $z$ so that $\lc z=\lc y$.
As $\deg y=\deg z=\tfrac{\beta}{2}$ and $bc+1$
is a square, Lemma~\ref{lem:eqdeg} gives $z=y\pm1$.
Consequently,
 $$ \deg(c-b)=\deg(z^2-y^2)=\tfrac{\beta}{2},$$
contradicting \eqref{eq:cb}, since $\alpha>0$.
Hence $\alpha=\beta=\gamma$.
Finally, $d_-=0$ and $\deg d_+>0$ by
\eqref{eq:degdplus}, so $1\notin\{d_+,d_-\}$ and
$\{1,a,b,c\}$ is not regular. This is~(A).

\emph{Case 2: $d_-\ne0$.} By \eqref{eq:dpdm} the product $d_+d_-$ has degree
at most $2\gamma$, so \eqref{eq:degdplus} gives
\[
  0\le\deg d_-\le 2\gamma-(\alpha+\beta+\gamma)=\gamma-\alpha-\beta\le0 .
\]
Hence $\gamma=\alpha+\beta$ and $d_-\in K\setminus\{0\}$. Now $a+1$ is a square by hypothesis, and $ad_-+1$ is a
square by \eqref{eq:extsquares}. Since $a$ is
nonconstant, Lemma~\ref{lem:const}(b) forces $d_-=1$, so $\{1,a,b,c\}$ is
regular. This is~(B).

The conditions in (A) and (B) cannot hold simultaneously,
since this would imply $\alpha=0$.
\end{proof}

\begin{proof}[Proof of Theorem~\ref{thm:regular}]
By Lemma~\ref{lem:const}(c), the polynomials $a,b,c$ are all
nonconstant. Hence Proposition~\ref{prop:regular} applies.

If alternative (A) holds, then $\alpha=\beta=\gamma$ and
$\{1,a,b,c\}$ is not regular. Proposition~\ref{prop:eqtriple}
now gives~(b) or~(c).

Suppose that alternative (B) holds. Then $\{1,a,b,c\}$ is
regular and $\gamma=\alpha+\beta$. By the symmetry of the
regularity condition \eqref{eq:regular}, $c$ is one of the
two regular extensions of the Diophantine triple $\{1,a,b\}$.
Hence, by \eqref{eq:extensions},
 $$ c=1+a+b+2ab\pm2xyr=(xy\pm r)^2-1.$$
By Lemma~\ref{lem:div}(i),
 $$ \deg(xy-r)=\deg y-\deg x <\deg x+\deg y=\deg(xy+r).$$
Since $\deg(c+1)=\gamma=2(\deg x+\deg y)$, only the plus
sign is possible. Thus
 $$ c=(xy+r)^2-1=1+a+b+2ab+2xyr$$
is the regular extension of $\{1,a,b\}$ of larger degree.
This proves~(a).
\end{proof}

\begin{remark}\label{rem:exceptions}
Both exceptional cases of Theorem~\ref{thm:regular} occur. For~(b), see
Lemma~\ref{lem:examples}(a) below. For~(c), let $\charop K=3$ and let
$w\in K[X]$ be nonconstant. Then $a=(w-1)^2-1$, $b=w^2-1$ and
$c=(w+1)^2-1$ satisfy
\[
  ab+1=(w^2-w-1)^2,\qquad bc+1=(w^2+w-1)^2,\qquad ac+1=w^4-4w^2+1=(w^2+1)^2,
\]
so that $\{1,a,b,c\}$ is a Diophantine quadruple in $K[X]$. The first two
identities hold in every characteristic. By
Proposition~\ref{prop:eqtriple}(ii), $abc+1$ is not a square in this case.
\end{remark}

\begin{remark}\label{rem:openreg}
Suppose that $\charop K\notin\{2,3,7\}$. By
Theorem~\ref{thm:regular}, any irregular Diophantine quadruple
$\{1,a,b,c\}$ in $K[X]$ with at least one nonconstant entry
and $\alpha\leq\beta\leq\gamma$ must satisfy
\[
  \gamma>\alpha+\beta.
\]
In characteristic zero, the gap principle of
\cite[Lemma~5]{DJ} gives the stronger bound
\[
  \gamma\geq\tfrac12(3\alpha+5\beta),
\]
since none of the exceptional quadruples $D_p$ contains $1$.

We do not know whether every Diophantine quadruple
$\{1,a,b,c\}$ in $K[X]$ with at least one nonconstant entry
is regular, even for $K=\mathbb{C}$. If the requirement that the quadruple contain $1$ is dropped,
irregular examples exist in $\mathbb{C}[X]$, as shown by
the quadruples $D_p$ from \cite{DJ}, whose only constant
entry is $\tfrac{\sqrt{-3}}{2}$. Over $\R[X]$, every
Diophantine quadruple with at least one nonconstant entry
is regular by \cite{FJ}.
\end{remark}

\section{Proofs of \texorpdfstring{Theorems~\ref{thm:main} and~\ref{thm:char}}{the main theorems}}\label{sec:proof}

We first show that the sets \eqref{eq:fam7} and \eqref{eq:fam3} are exotic
Diophantine triples.

\begin{lemma}\label{lem:examples}
Let $A$ be an integral domain.
\begin{itemize}
\item[\textup{(a)}] If $\charop A=7$ and $x\in A[X]$ is nonconstant, then
$a=x^2-1$, $b=2x^2-1$, $c=4x^2-1$ form an exotic Diophantine triple in
$A[X]$. More precisely,
\[
\begin{aligned}
a+1&=x^2, & b+1&=(3x)^2, & c+1&=(2x)^2,\\
ab+1&=(3x^2+3)^2, & ac+1&=(2x^2+4)^2, & bc+1&=(x^2+4)^2,
\end{aligned}
\qquad abc+1=(x^3)^2 .
\]
\item[\textup{(b)}] If $\charop A=3$ and $w\in A[X]$ is nonconstant, then
$a=w^2-1$, $b=(w+1)^2-1$, $c=(w^2+w+1)^2-1$ form an exotic Diophantine triple
in $A[X]$. More precisely,
\[
\begin{aligned}
ab+1&=(w^2+w-1)^2, & ac+1&=(w^3+w^2-w+1)^2,\\
bc+1&=(w^3-w^2+1)^2, & abc+1&=(w^4-w^3+w^2+1)^2 .
\end{aligned}
\]
\end{itemize}
In both cases all three entries are nonconstant.
\end{lemma}

\begin{proof}
The displayed identities follow by direct expansion in the
respective characteristics. In (b), $a+1$, $b+1$ and $c+1$ are squares by
definition. In (a) the entries are distinct, since $b-a=x^2$,
$c-b=2x^2$ and $c-a=3x^2$ are nonzero. In (b) they are distinct, since
$b-a=2w+1\ne0$ and $\deg c=2\deg a=2\deg b$.
\end{proof}

\begin{proposition}\label{prop:anyK}
Let $\{a,b,c\}$ be an exotic Diophantine triple in $K[X]$ having a
nonconstant entry and no entry equal to $1$. Then one of the following holds:
\begin{itemize}
\item[\textup{(i)}] $\charop K=7$ and
$\{a,b,c\}=\{x^2-1,\ 2x^2-1,\ 4x^2-1\}$ for some nonconstant $x\in K[X]$;
\item[\textup{(ii)}] $\charop K=3$ and
$\{a,b,c\}=\{w^2-1,\ (w+1)^2-1,\ (w^2+w+1)^2-1\}$ for some nonconstant
$w\in K[X]$.
\end{itemize}
\end{proposition}
\begin{proof}
By Lemma~\ref{lem:const}(c), the polynomials $a,b,c$ are
nonconstant. We label them so that $\alpha\le\beta\le\gamma$.
By Proposition~\ref{prop:degbound}, $\gamma\le\alpha+\beta$.
Since $\{1,a,b,c\}$ is a Diophantine quadruple,
Theorem~\ref{thm:regular} applies.

Alternative~(b) gives~(i) immediately. Alternative~(c) is
excluded by Proposition~\ref{prop:eqtriple}(ii), since
$abc+1$ is a square.

Suppose that alternative~(a) holds. Write
$$ a=x^2-1,\qquad b=y^2-1,$$
with $x,y\in K[X]$, and choose $r\in K[X]$ with
$r^2=ab+1$ and $\lc r=\lc{xy}$. By \eqref{eq:cformula},
we have $c=z^2-1$, where $z=xy+r$.
By Lemma~\ref{lem:div}(i),
\begin{equation*}\label{eq:z}
  \deg z=\deg r=\deg x+\deg y,\qquad \lc z=2\lc r.
\end{equation*}
The seventh square condition implies that
$$  (r^2-1)(z^2-1)+1=abc+1$$
is a square in $K[X]$. Hence Lemma~\ref{lem:eqdeg}
applies to $(p,q)=(r,z)$.

Since $\lc z=2\lc r$ and $z-2r=xy-r\ne0$ by
Lemma~\ref{lem:div}(i), $z$ cannot be a constant multiple
of $r$. Thus
$$  z=\varepsilon r+\delta,\qquad \varepsilon,\delta\in\{1,-1\}.$$
Comparing leading coefficients, we obtain $\varepsilon=2$,
so that $2=-1$ in $K$, that is, $\charop K=3$.
Moreover,
 $$ xy-r=z-2r=\delta.$$
By Lemma~\ref{lem:div}(i),
$\deg y-\deg x=\deg(xy-r)=0$, so that $\deg x=\deg y$.
Applying Lemma~\ref{lem:eqdeg}(c) to $(p,q)=(x,y)$ and
$h=r$, with $\lambda=\delta$, we obtain
 $$ y=\delta x+\delta'$$
for some $\delta'\in\{1,-1\}$.

Put $w=\delta\delta'x$. Then
 $$ x^2=w^2,\qquad y=\delta'(w+1),\qquad xy=\delta w(w+1).$$
Since $2=-1$ in $K$, we have
  $$z=xy+r=2xy-\delta=-\delta(w^2+w+1).$$
Consequently,
$$  \{a,b,c\}=\{w^2-1,\ (w+1)^2-1,\ (w^2+w+1)^2-1\},$$
which proves~(ii).
\end{proof}

\begin{proof}[Proof of Theorem~\ref{thm:main}]
This is the case $K=\C$ of Proposition~\ref{prop:anyK}.
\end{proof}

\begin{proof}[Proof of Theorem~\ref{thm:char}]
Let $K$ be an algebraic closure of the field of fractions of $A$. The
inclusion $A[X]\subseteq K[X]$ preserves degrees, distinctness, the elements
$0$ and $1$, and squares.

Suppose first that $\charop A\ne2$, and let $\{a,b,c\}$ be an exotic
Diophantine triple in $A[X]$ with a nonconstant entry and no entry equal to
$1$. Then $\{a,b,c\}$ is such a triple in $K[X]$ as well, so
Proposition~\ref{prop:anyK} applies. It follows that
$\charop A=\charop K\in\{3,7\}$, proving~(i).
In characteristic~$7$, the triple has the form
\eqref{eq:fam7} for some $x\in K[X]$, while in
characteristic~$3$ it has the form \eqref{eq:fam3}
for some $w\in K[X]$. We now show that in either case
the parameter belongs to $A[X]$.

Let $t$ denote the parameter $x$ in \eqref{eq:fam7} or
$w$ in \eqref{eq:fam3}. In either case,
$t^2-1\in\{a,b,c\}$. Since $\{a,b,c\}$ is an exotic
Diophantine triple in $A[X]$, there exists $t_0\in A[X]$
such that $t^2=t_0^2$. Hence $t=\pm t_0\in A[X]$.
This proves the ``only if'' parts of~(ii) and~(iii).
The converse implications follow from
Lemma~\ref{lem:examples}, since the corresponding
parameters are necessarily nonconstant.

Finally, suppose that $\charop A=2$. Since
$(f+1)^2=f^2+1$ for every $f\in A[X]$, it follows that
$f+1$ is a square if and only if $f$ is a square.
Thus the first three square conditions are equivalent to
$a,b,c$ being squares in $A[X]$. In this case $ab$, $ac$,
$bc$ and $abc$ are also squares, so the remaining four
conditions follow. This proves~(iv).

The last assertion follows from~(i)--(iv) by taking
$\{X^2,X^4,X^6\}$ in characteristic~$2$, $w=X$ in
\eqref{eq:fam3} in characteristic~$3$ and $x=X$ in
\eqref{eq:fam7} in characteristic~$7$.
\end{proof}

\begin{remark}\label{rem:sharp}
The exclusions in Theorems~\ref{thm:main} and~\ref{thm:char}
cannot be dropped in general. Constant examples and triples
containing $1$ were discussed in the Introduction
(see \eqref{eq:sharp1}).
If zero were allowed, then for every integral domain $A$ and
every nonconstant $k\in A[X]$, the set
 $$ \{0,\ k^2-1,\ (k+1)^2-1\}$$
would satisfy all seven square conditions without containing
$1$ (see also \cite[Remark~3.2]{JR}).
\end{remark}

\begin{remark}\label{rem:where}
The proofs show precisely how the seventh square condition and the
exceptional characteristics enter.

(1) In the proof of Proposition~\ref{prop:anyK}, the seventh
square condition $abc+1=\square$ plays a twofold role.  
First, it yields the degree bound in Proposition~\ref{prop:degbound},
which, by Theorem~\ref{thm:regular}, forces regularity of the
associated quadruple $\{1,a,b,c\}$, apart from the equal-degree
alternatives \textup{(b)} and \textup{(c)} of that theorem.
It is then used again to
exclude the regular case when $\charop K\ne3$, and to determine it when
$\charop K=3$. Thus, no general regularity theorem for
Diophantine quadruples over $K[X]$ is needed.

(2) The prime $7$ enters only through the relation $\rho^3=\pm1$ of
Lemma~\ref{lem:rho}(ii), in Case~2 of the proof of
Proposition~\ref{prop:eqtriple}. The exotic triples \eqref{eq:fam7} consist
of three polynomials of the same degree. The associated quadruple $\{1,a,b,c\}$ is irregular,
although the triple $\{a,b,c\}$ satisfies \eqref{eq:cab}.
Indeed, in characteristic~$7$, $4x^2-1=(x^2-1)+(2x^2-1)-2(3x^2+3)$.

(3) 
The identity $2=-1$ singles out characteristic~$3$
in Case~1 of the proof of Proposition~\ref{prop:eqtriple},
in Lemma~\ref{lem:div}(ii) and in the regular case
of the proof of Proposition~\ref{prop:anyK}.
 For the exotic triples \eqref{eq:fam3} the
quadruple $\{1,a,b,c\}$ is regular and $c$ is given by
\eqref{eq:cformula}: with $x=w$, $y=w+1$ and $r=w^2+w-1$ we have
$xy+r=2w^2+2w-1=-(w^2+w+1)$. Here $z=xy+r=-r+1$, which is compatible with
$\lc z=2\lc r$ only because $2=-1$.

(4) In characteristic $2$ the problem degenerates, as the proof of
Theorem~\ref{thm:char}(iv) shows. Regularity fails as well: for example,
$\{1,X^2,X^4,X^6\}$ is a Diophantine quadruple in $\F_2[X]$ with
$\deg c\le\deg a+\deg b$, and it is not regular, since in characteristic $2$
condition \eqref{eq:regular} reduces to $a+b+c+d=0$.
\end{remark}

\section*{Acknowledgements}
This work was supported by the Croatian Science Foundation Grant
No.\ IP-2022-10-5008 (TEBAG). The first author (Z.~F.) acknowledges support from the project
``Implementation of cutting-edge research and its application as part
of the Scientific Center of Excellence for Quantum and Complex Systems,
and Representations of Lie Algebras'' (Grant No.\ PK.1.1.10.0004),
co-financed by the European Union through the European Regional
Development Fund under the Competitiveness and Cohesion Programme
2021--2027. She also acknowledges support from the European Union
(NextGenerationEU) through the National Recovery and Resilience Plan
2021--2026 under the institutional grant of the University of Zagreb
Faculty of Science (IK IA 1.1.3.\ Impact4Math).
The second author (A.~J.) was supported by the European Union
NextGenerationEU, project number uniri-iz-25-62-ALGEBRA.

The authors acknowledge the use of ChatGPT (OpenAI) and Claude (Anthropic) in
the preparation of this work. All statements and proofs have been carefully checked
and revised by the authors, who take full responsibility
for the mathematical correctness of the results.


\begin{thebibliography}{99}

\bibitem{BJ}
S.~Buja\v{c}i\'c Babi\'c and A.~Jurasi\'c,
\emph{Regularity of Diophantine quadruples over $\Q(i)[X]$},
preprint, arXiv:2607.28152 [math.NT], 2026.

\bibitem{D01}
A.~Dujella,
\emph{An absolute bound for the size of Diophantine $m$-tuples},
J.\ Number Theory \textbf{89} (2001), 126--150.

\bibitem{Dujella-book}
A.~Dujella,
\emph{Diophantine $m$-tuples and Elliptic Curves},
Developments in Mathematics, vol.~79, Springer, Cham, 2024.

\bibitem{Dujella-Fuchs}
A.~Dujella and C.~Fuchs,
\emph{Complete solution of the polynomial version of a problem of
Diophantus},
J.\ Number Theory \textbf{106} (2004), 326--344.

\bibitem{DJ}
A.~Dujella and A.~Jurasi\'c,
\emph{On the size of sets in a polynomial variant of a problem of
Diophantus},
Int.\ J.\ Number Theory \textbf{6} (2010), 1449--1471.

\bibitem{DKP}
A.~Dujella, M.~Kazalicki and V.~Petri\v{c}evi\'c,
\emph{Seven squares from three numbers},
Publ.\ Math.\ Debrecen, to appear.
arXiv:2604.08729 [math.NT], 2026.

\bibitem{Dujella-Luca}
A.~Dujella and F.~Luca,
\emph{On a problem of Diophantus with polynomials},
Rocky Mountain J.\ Math.\ \textbf{37} (2007), 131--157.

\bibitem{DS}
A.~Dujella and L.~Szalay,
\emph{Four squares from three numbers},
preprint, arXiv:2506.14013 [math.NT], 2025.

\bibitem{FJ}
A.~Filipin and A.~Jurasi\'c,
\emph{A polynomial variant of a problem of Diophantus and its consequences},
Glas.\ Mat.\ Ser.\ III \textbf{54} (2019), 21--52.

\bibitem{FJ2}
A.~Filipin and A.~Jurasi\'c,
\emph{Diophantine quadruples in $\Z[i][X]$},
Period.\ Math.\ Hungar.\ \textbf{82} (2021), 198--212.

\bibitem{J4}
A.~Jurasi\'c,
\emph{Four squares from three real polynomials},
Rad Hrvat.\ Akad.\ Znan.\ Umjet.\ Mat.\ Znan., to appear.
arXiv:2607.06586 [math.NT], 2026.

\bibitem{JR}
A.~Jurasi\'c,
\emph{On exotic Diophantine triples in $\R[X]$},
Glas.\ Mat.\ Ser.\ III, to appear.
arXiv:2607.06227 [math.NT], 2026.

\end{thebibliography}
\end{document}